\documentclass[12pt,a4paper,reqno]{amsart}
\usepackage[T1]{fontenc}
\usepackage{lmodern,amsmath,amssymb,amsthm}
\usepackage[a4paper,textwidth=145mm,textheight=220mm,centering,headsep=7mm]{geometry}
\usepackage{xcolor}
\definecolor{linkink}{HTML}{155466}
\usepackage[colorlinks=true,linkcolor=linkink,citecolor=linkink,urlcolor=linkink,
  pdfdisplaydoctitle=true,bookmarksnumbered=true]{hyperref}
\usepackage{bookmark}
\hypersetup{pdftitle={The Full-Denominator Lang-Rohrlich Conjecture via CM Labels and a Fermat Period Matrix},
  pdfauthor={Ziqian Wang},
  pdfkeywords={Gamma values, Fermat hypersurfaces, period matrices, CM periods, Lean}}
\newtheorem{thm}{Theorem}[section]
\newtheorem{lem}[thm]{Lemma}
\newtheorem{prop}[thm]{Proposition}
\newtheorem{cor}[thm]{Corollary}
\theoremstyle{definition}

\theoremstyle{remark}

\numberwithin{equation}{section}
\newcommand{\Q}{\mathbb Q}
\newcommand{\C}{\mathbb C}
\newcommand{\Z}{\mathbb Z}
\newcommand{\F}{\mathbb F}
\newcommand{\PP}{\mathbb P}
\newcommand{\kbar}{\overline{\mathbb Q}}
\newcommand{\one}{\mathbf 1}
\newcommand{\dR}{\mathrm{dR}}

\newcommand{\trdeg}{\operatorname{trdeg}}
\newcommand{\Gal}{\operatorname{Gal}}
\newcommand{\GL}{\operatorname{GL}}
\newcommand{\rk}{\operatorname{rank}}

\newcommand{\OAIlink}[2]{\href{https://raw.githubusercontent.com/openai/math/0a7d702ba75db81ba09de7600adeefcd637588c1/preprints/Monodromy-and-algebraic-relations-among-periods-December-11-2026/paper.pdf\#page=#1}{#2}}
\allowdisplaybreaks[1]
\newcommand{\src}[2]{\href{https://github.com/openai/math/blob/0a7d702ba75db81ba09de7600adeefcd637588c1/lean/OAI/NumberTheory/Transcendence/#1}{#2}}
\newcommand{\A}{\kbar}
\newcommand{\Gm}{\mathbb G_m}

\newcommand{\code}[1]{\texttt{\detokenize{#1}}}
\title[CM labels and the Lang--Rohrlich conjecture]{The Full-Denominator Lang--Rohrlich\\
Conjecture via CM Labels\\and a Fermat Period Matrix}
\author{Ziqian Wang}
\thanks{Xiamen University. \quad ORCID \href{https://orcid.org/0009-0008-0082-2502}{0009-0008-0082-2502}.}
\thanks{\textit{Email.} \href{mailto:37520232205033@stu.xmu.edu.cn}{\texttt{37520232205033@stu.xmu.edu.cn}},
 \href{mailto:480267967@qq.com}{\texttt{480267967@qq.com}}.}
\date{January 2, 2027}

\begin{document}
\begin{abstract}
For every integer \(N>2\) we give an unconditional proof that
\(\pi\) and the values \(\Gamma(a/N)\), \(1\le a<N\), generate a
field of transcendence degree \(1+\varphi(N)/2\) over
\(\overline{\mathbb Q}\). We determine their polynomial relation
ideal by grouping monomials with the same residue weights.
The proof applies OpenAI's CM label theorems and uses a finite
Fourier calculation that includes imprimitive characters.
The same weights describe the connected arithmetic monodromy
of a rank \(N-1\) Fermat summand and the algebraic locus of its
period matrix. We give a uniform construction of rational tensor
summands and a dyadic degree bound. The numerical formula and the
equal-weight ideal identity are checked in Lean with the upstream
proofs included.
\end{abstract}
\maketitle

\section{Introduction}\label{sec:intro}

Fix an integer \(N>2\). Work over the algebraic closure \(\A\) of
\(\Q\) in \(\C\). Set
\(S=\{1,\ldots,N-1\}\), \(U_N=(\Z/N\Z)^\times\), and put
\[
 \gamma_a=\Gamma(a/N),\qquad Z_a=\gamma_a^N,\qquad
 y=(\pi,\gamma_1,\ldots,\gamma_{N-1}),\qquad F_N=\A(y).
\]
The subscript \(a\) runs over all of \(S\). Thus the reduced
denominators occurring in the list run through all divisors of
\(N\) greater than one. This distinction matters even for a
square-free modulus.

For \(a\in S\) define the integer-valued function
\(h_a(u)=N-[ua]_N\) on \(U_N\), using least positive residues.
Let \(\one\) denote the constant function with value one. Our two
weight maps, written as matrices with rows indexed by \(U_N\), are
\begin{equation}\label{eq:weights}
 H_N=(h_1,\ldots,h_{N-1}),\qquad B_N=(N\one,H_N).
\end{equation}
Write \(X=(X_0,\ldots,X_{N-1})\) and
\(I_N=\ker(\A[X]\longrightarrow\C,\ X_j\mapsto y_j)\).
For an integer vector \(p\) put \(p=p^+-p^-\) with disjoint
nonnegative parts.

\begin{thm}[Full grid]\label{thm:main}
For every \(N>2\) one has
\begin{equation}\label{eq:main}
             \trdeg_{\A}F_N=\rk_{\Q}H_N=1+\varphi(N)/2.
\end{equation}
For \(p\in\Z^N\), the number \(y^p\) is algebraic exactly when
\(B_Np=0\). The complete relation ideal is
\begin{equation}\label{eq:ideal}
 I_N=\bigl(X^m-y^{m-n}X^n:
          m,n\in\Z_{\ge0}^{N},\ B_Nm=B_Nn\bigr).
\end{equation}
For any integral basis \(\mathcal B\) of \(\ker_{\Z}B_N\) it also equals
\begin{equation}\label{eq:sat}
 \bigl(X^{p^+}-y^p X^{p^-}:p\in\mathcal B\bigr)
                           :(X_0\cdots X_{N-1})^\infty .
\end{equation}
The coefficients in \eqref{eq:ideal} can be recovered from the
classical reflection and multiplication formulas by taking positive
roots of positive algebraic numbers.
\end{thm}

We use one matrix for three purposes. The columns of \(H_N\)
are the CM labels of the \(Z_a\) on a common cyclotomic quotient.
They also record the valuations of conjugate Frobenius eigenvalues
at any one split prime. Finally, their integral relations are
precisely the characters trivial on the connected arithmetic
monodromy group of a Fermat summand. This last assertion will
require a converse to the one-prime separation test.

\begin{thm}[Period matrix]\label{thm:matrix}
Let \(V_N\) be the rank \(N-1\) summand defined in
Section~\ref{sec:fermat}, and \(M\) its de Rham to Betti comparison
in algebraic bases. Then
\[
        \A(M)=\A(M^{-1})=\A(Z_a:a\in S).
\]
Here a matrix in a field generator list stands for all its entries.
In split coordinates the connected \(2\)-adic arithmetic
monodromy group over \(\Q(\zeta_N)\) and the torus of the complex
period locus have the same character presentation
\[
                \Z^S\longrightarrow\sum_{a\in S}\Z h_a,
                \qquad e_a\longmapsto h_a .
\]
More precisely, after extending scalars to \(\C\), the locus in
\(\GL_{N-1}\) defined by all polynomial relations over \(\A\)
of \(M\) is one translate of this torus in diagonal coordinates.
\end{thm}

\subsection{Relation to earlier work}
Goel \cite[Theorem~1.2(1)]{Goel} gives the full-denominator
transcendence degree and the positive-root description of the
relations. Xiang \cite[Theorem~1.1 and Proposition~5.5]{Xiang}
gives a joint independence criterion and explicit independent
families. In particular, the numerical conclusion also follows
by combining that criterion with the classical upper bound.
Long and Le Blanc \cite[Proposition~9.1]{LL} treat distinct-weight
monomials under a CM hypothesis. For the distinction between a
primitive list and the full grid see Zhang and Yang
\cite[Propositions~2.1--2.2]{ZY}. Kosters \cite{Kosters}
formalizes a reduction with a CM label input.

We give a direct deduction from OpenAI's proved CM label results
\cite{OAI}, identify the same lattice on the arithmetic and
complex sides of the matrix, and supply the Lean derivation with
its upstream proof terms. The proof of Theorem~\ref{thm:main}
ends in Section~\ref{sec:rank}. Section~\ref{sec:fermat}
establishes Theorem~\ref{thm:matrix}. Section~\ref{sec:frob} gives
quantitative tensor constructions. Section~\ref{sec:proofs}
specifies exactly what the accompanying formalization checks.

\paragraph{Change from earlier versions.}
Versions 1--3 used reductions through a Fermat matrix.
Version 4 \cite{Wang} used restricted forms of Theorems 5.2 and
5.5 of \cite{Mono} as hypotheses. We now prove the numerical
and ideal statements without these hypotheses. The change is
in the input to the argument. We use CM labels for the actual
numbers and make no claim to prove either general comparison
theorem here.

\section{CM labels and the relation ideal}\label{sec:labels}

Put \(G=\Gal(\A/\Q)\), and write
\(E(x)=\exp(2\pi i x)\) for \(x\in\Q\).
For \(g\in G\) let \(c_g(x)\) be the unique rational number in
\([0,1)\) such that \(E(c_g(x))=g(E(x))\). This is defined since
\(E(x)\) is a root of unity. We use the following results from the
OpenAI library \cite{OAI}. Source names and verification scope are
given in Section~\ref{sec:proofs}.

\paragraph{CM labels.}
There is a multiplicative group \(C\subset\C^\times\) with an additive
label \(\ell:C\longrightarrow \Q^G\). For every finite family
\((x_i)_{i\in I}\) in \(C\),
\begin{align}
 \trdeg_{\A}\A(x_i:i\in I)
   &=\dim_\Q\langle\ell(x_i):i\in I\rangle_\Q, \label{eq:rank}\\
 \sum_i a_i x_i=0\quad(a_i\in\A)
   &\ \Longrightarrow\
   \sum_{i:\,\ell(x_i)=v} a_i x_i=0
               \quad(v\in\Q^G). \label{eq:cancel}
\end{align}
Moreover, \(\ell(x)=0\) for \(x\in C\) implies \(x\in\A^\times\).
For each nonintegral \(x\in\Q\) one has
\begin{equation}\label{eq:gamma}
 \Gamma(x)\in C,\qquad
 \ell(\Gamma(x))(g)=1-c_g(x).
\end{equation}
Here \(\Gamma\) is the usual complex Gamma function. All three
formulas refer to the same choice of label. Formula~\eqref{eq:cancel}
alone with the membership and label calculation suffices for the
nonvanishing step.

\paragraph{Reading these statements from the source.}
In the notation of the library take \(C\) to be the nonzero complex
numbers whose multiplicative classes lie in \texttt{cmSpace}.
Here \(\mathrm{mclass}(x)\) is the class of a complex logarithm
modulo the rational span of logarithms of nonzero algebraic
numbers. This is independent of the branch since \(2\pi i\)
is in that span. Exponentiating after clearing denominators shows
that the kernel on \(\C^\times\) is \(\A^\times\). Take
an \(L\) supplied by \texttt{Labels.assembled.exists\_label} and
put \(\ell(x)=L(\mathrm{mclass}(x))\). The class of a product of
nonzero numbers is the sum of the two classes. The definition by a
linear subspace therefore gives closure under products and inverses.
Injectivity on that subspace gives the assertion about label zero,
since a nonzero number of class zero is algebraic. The fields
\texttt{trdeg\_eq} and \texttt{cancellation} give \eqref{eq:rank}
and \eqref{eq:cancel}. The field \texttt{gamma} of
\texttt{GammaLabels.assembled} applies to every such \(L\).
Its predicate \texttt{Cyc} is precisely the condition defining
\(c_g(x)\).

\subsection{A common cyclotomic quotient}

Put \(\zeta_N=E(1/N)\) and \(K=\Q(\zeta_N)\).
The map \(r:G\longrightarrow U_N\) given by
\(g(\zeta_N)=\zeta_N^{r(g)}\) is onto by cyclotomic irreducibility
and extension of embeddings. For all \(a\in S\) we have
\(E(a/N)=\zeta_N^a\). In particular \(c_g(a/N)=[r(g)a]_N/N\)
even if \(a\) is a nonunit. With \(r^*\) denoting pullback, we get
\begin{equation}\label{eq:pullback}
 \ell(\gamma_a)=r^*(h_a/N),\qquad
 \ell(Z_a)=r^*h_a,\qquad \ell(\pi)=r^*\one .
\end{equation}
For the last equality use
\(\pi=\gamma_1\gamma_{N-1}\sin(\pi/N)\) and
\(h_1+h_{N-1}=N\one\). The sine is nonzero and algebraic,
and \(C\) contains \(\A^\times\) with label zero.

\begin{prop}\label{prop:sep}
For a finite list \((p_i)_{i\in I}\) in \(\Z^N\) the field
\(\A(y^{p_i}:i\in I)\) has transcendence degree
\(\dim_\Q\langle B_Np_i:i\in I\rangle_\Q\).
A linear relation over \(\A\) among the \(y^{p_i}\) splits
into relations on the fibres of \(i\mapsto B_Np_i\).
In particular, pairwise different weights give linearly
independent monomials.
\end{prop}
\begin{proof}
The label of \(y^p\) is \(r^*(B_Np/N)\). Pullback is injective,
so it preserves ranks and equality of weights. Apply
\eqref{eq:rank} and \eqref{eq:cancel} to the list of nonzero
monomials. A singleton fibre in a vanishing sum has zero coefficient.
\end{proof}

\subsection{Two descriptions of the ideal}
The label-zero criterion gives \(y^p\in\A^\times\) if and only
if \(B_Np=0\). In particular, every generator on the right of
\eqref{eq:ideal} is defined over \(\A\) and vanishes at \(y\).
Given a polynomial in \(I_N\), apply Proposition~\ref{prop:sep}
to its finite support. In one weight class \(J\) choose \(n\in J\).
Then
\[
 \sum_{m\in J}a_m X^m
 =\sum_{m\in J}a_m(X^m-y^{m-n}X^n)
   +\left(\sum_{m\in J}a_m y^{m-n}\right)X^n.
\]
The final coefficient is zero by division of the class relation
by \(y^n\). Summing proves \eqref{eq:ideal} in the polynomial ring.

In the Laurent ring write \(T_p=y^{-p}X^p\) for
\(p\in\ker_\Z B_N\). The identities
\[
 T_{p+q}-1=T_p(T_q-1)+(T_p-1),\qquad
 T_{-p}-1=-T_{-p}(T_p-1)
\]
reduce the generators to \(T_p-1\) for \(p\in\mathcal B\).
Contraction after inverting \(X_0\cdots X_{N-1}\) gives
\eqref{eq:sat}, since every \(y_j\) is nonzero. There are two
distinct operations here. One takes an integral basis of the
whole kernel. One then saturates the resulting polynomial ideal
by the product of the variables.

\subsection{Which torus acts on a matrix?}\label{sec:torus}
Let \(x=(x_1,\ldots,x_b)\in C^b\) and let \(w_j\) be characters of
a torus \(T\) over \(\A\). For \(B_0,D_0\in\GL_b(\A)\) put
\[
 M(t)=B_0\operatorname{diag}(w_j(t)x_j)D_0,\quad
 \lambda(p)=\sum_jp_j\ell(x_j),\quad w(p)=\sum_jp_jw_j
 \quad(p\in\Z^b).
\]
Write the character lattice additively. The \(\A\)-locus of a
matrix in \(\GL_b\) means the common zero set in \(\GL_b(\C)\)
of all regular functions over \(\A\) vanishing there.

\begin{prop}\label{prop:orbit}
The orbit \(\{M(t):t\in T(\C)\}\) is contained in the
\(\A\)-locus of \(M(1)\) exactly when
\(\ker\lambda\subseteq\ker w\). The orbit equals the locus
exactly when the kernels agree. The same assertions hold for
the inverse matrices.
\end{prop}
\begin{proof}
Left and right multiplication by the inverse basis matrices
identify the problem with one on the diagonal torus, which is
closed in \(\GL_b\). The grouping argument above, applied with
\(\lambda\) in place of \(B_N\), gives the equations
\(X^p=x^p\) for \(p\in\ker\lambda\) in its Laurent ring.
Translating by \(x^{-1}\) gives the subgroup cut out by this
kernel. The image of \(t\mapsto(w_j(t))_j\) is the subtorus
cut out by \(\ker w\). Indeed the image lattice is free, and
each homomorphism from that lattice to \(\C^\times\) extends
to the ambient character lattice by Smith normal form and
extraction of roots. Both kernels are saturated, their targets
being torsion-free. The two claims follow by reversing the
inclusions of character kernels. Inversion is an automorphism
of the variety \(\GL_b\) over \(\A\).
\end{proof}

\section{Rank on the full grid and the classical formulas}\label{sec:rank}

\subsection{A finite Fourier transform}
Write \(b_{a/N}(u)=1/2-\{ua/N\}\), with braces denoting fractional
part. The identity \(h_a/N=\one/2+b_{a/N}\) separates the constant
and odd parts. We show directly that every odd character occurs.
This argument avoids division by an imprimitive Gauss sum.

\begin{lem}\label{lem:rank}
The \(b_{a/N}\), for \(a\in S\), span the whole space of odd
rational-valued functions on \(U_N\).
\end{lem}
\begin{proof}
Extend scalars to \(\C\). On \(\Z/N\Z\) let \(s(0)=0\),
\(s(j)=1/2-j/N\) for \(1\le j<N\). For an odd character
\(\chi\) of \(U_N\), extend \(\chi\) by zero on nonunits and set
\[
       F(j)=\sum_{a\bmod N}\chi(a)E(-aj/N).
\]
By additive orthogonality, for \(m\ge1\),
\[
 \sum_{j\bmod N} F(j)\sin(2\pi mj/N)
      =\frac{N}{2i}\bigl(\chi(m)-\chi(-m)\bigr)
      =\frac{N}{i}\chi(m).
\]
The sine series of \(s(j)\) is
\(\sum_{m\ge1}\sin(2\pi mj/N)/(\pi m)\), also at \(j=0\).
Indeed for \(j\ne0\) take imaginary parts in
\(-\log(1-tE(j/N))\) as \(t\uparrow1\) and use Dirichlet
convergence and Abel's theorem. Applying the displayed identity
to partial sums and passing to the limit gives
\[
      C_\chi:=\sum_{j\bmod N}F(j)s(j)
              =\frac{N}{\pi i}L(1,\chi)\ne0 .
\]
Here \(\chi\) is nonprincipal. Dirichlet nonvanishing applies
also to an induced character, since the removed Euler factors
are nonzero at \(1\) \cite[\S25.15]{DLMF}. For \(u\in U_N\)
we have \(F(u^{-1}j)=\chi(u)F(j)\). Thus
\[
       \sum_{j=1}^{N-1} F(j)b_{j/N}(u)=\chi(u)C_\chi .
\]
Odd characters form a basis of the odd functions over \(\C\).
The rank of the rational column matrix is unchanged by extension
of scalars, proving the assertion.
\end{proof}

Since \(h_a+h_{N-a}=N\one\), the spans of \(H_N\) and \(B_N\)
are both the direct sum of the constants and the odd space.
The involution \(u\mapsto-u\) has no fixed points for \(N>2\).
Consequently each rank is \(r_N:=1+\varphi(N)/2\).
Proposition~\ref{prop:sep} applied to the individual coordinates
now proves \eqref{eq:main}. More generally it gives the rank for
any sublist or family of Laurent monomials.

\subsection{Recovering the algebraic coefficients}
The weight test alone does not prescribe a procedure for computing
the algebraic number \(y^p\) when \(B_Np=0\). We record the
classical distribution argument to supply one.

Represent the nonzero classes \(x\in N^{-1}\Z/\Z\) in \((0,1)\).
Put \(b_x(u)=1/2-\{ux\}\) and \(g(x)=\Gamma(x)/\sqrt\pi\),
where the braces denote fractional part.
Consider the rational vector space on symbols \(s_x\) modulo
\[
 s_{1-x}=-s_x,\qquad
 s_{a/d}=\sum_{j=0}^{p-1}s_{(a+jd)/(pd)}
 \quad(1\le a<d,\ (a,d)=1,\ pd\mid N),
\]
where \(p\) ranges over primes in the second relation. Sending \(s_x\) to \(b_x\) respects these relations by summation over
the \(p\) lifts. We show that this identifies the space with the odd
functions on \(U_N\). The action on symbols multiplies their subscripts
by units, and the corresponding action on functions is
\(f(v)\mapsto f(uv)\) for \(u\in U_N\).

Over \(\C\), fix an odd character \(\chi\) of conductor \(f\).
The symbols of exact denominator \(d\mid N\) are permuted through
the regular action of \(U_d\), since \(U_N\to U_d\) is onto.
They contribute to the \(\chi\)-component only for \(f\mid d\),
and then through the single vector
\(V^\chi_d=\sum_{a\in U_d}\overline{\chi_d(a)}s_{a/d}\),
where \(\chi_d\) is induced by the primitive character \(\chi_f\).
For \(pd\mid N\), summing the lift relations gives
\[
 V^\chi_{pd}=
 \begin{cases}
 V^\chi_d & p\mid d,\\
 (1-\overline{\chi_d(p)})V^\chi_d & p\nmid d .
 \end{cases}
\]
In the second case the one lift divisible by \(p\) reduces to the
numerator \(p^{-1}a\bmod d\) at level \(d\). Thus \(V^\chi_f\) spans the
component, including when one of the factors vanishes.
Each odd component therefore has dimension at most one.
Even components vanish by reflection. Lemma~\ref{lem:rank}
shows that the map to odd functions is onto, so it is an
isomorphism by this dimension bound.

For example, at level \(21\) take the nontrivial character of
conductor \(3\). Its value at \(7\) is one. The component of
the primitive list at level \(21\) vanishes, while the list
contains the necessary level \(3\) columns as soon as we allow
\(a=7,14\). This illustrates why the full grid is used.

In the additive notation of
\(\C^\times/\kbar^\times\), a rational vector space by divisibility
and absence of torsion, \(s_x\mapsto[g(x)]\) is also well defined.
Indeed reflection and multiplication \cite[\S5.5]{DLMF} give
\[
 g(x)g(1-x)=\sin(\pi x)^{-1},\qquad
 \prod_{j=0}^{p-1}g((x+j)/p)=2^{(p-1)/2}p^{1/2-x}g(x).
\]
All factors outside the \(g\)'s are positive algebraic numbers.
For a monomial \(y^p=\pi^k\prod_a\gamma_a^{m_a}\) of weight zero, the odd part
therefore gives \(\sum_a m_a[g(a/N)]=0\), and the constant part
gives \(k+\sum_a m_a/2=0\).
To compute the coefficient, express the zero symbol sum as a
rational linear combination of the displayed reflection and
lift relations by linear algebra. Clear denominators by a positive
integer \(d\). Multiplying the corresponding numerical identities
then gives \((y^p)^d\) explicitly. All entries of \(y\) are
positive real numbers, so the positive \(d\)-th root is unique.
This proves the last assertion of Theorem~\ref{thm:main}.

\begin{cor}\label{cor:rational}
Every algebraic relation over \(\A\) among \(\pi\) and a finite
list of Gamma values at rational arguments away from the poles
is obtained by the equal-weight construction, with recurrence
and algebraic rescaling.
\end{cor}
\begin{proof}
Use \(\Gamma(x+1)=x\Gamma(x)\) to move nonintegral arguments
into \((0,1)\), and evaluate positive integral arguments by
factorials. Take a common denominator \(N>2\). Apply the grouping
proof of \eqref{eq:ideal} to the selected columns, allowing
repetitions, and undo the nonzero rational rescalings. An
algebraic constant coordinate contributes its own linear
equation. The coefficient calculation above is allowed to use
intermediate denominators dividing \(N\).
\end{proof}

\section{An explicit Fermat comparison matrix}\label{sec:fermat}

We return to \(K=\Q(\zeta_N)\) with its indicated complex
embedding. For rational Betti cohomology write \(V_B\) for the
selected summand and take its lattice by intersection with
integral cohomology modulo torsion. Use algebraic de Rham
cohomology over \(K\) and geometric \'etale cohomology with
\(\Q_2\)-coefficients for the other two realizations. Fix an
embedding \(\A\hookrightarrow\overline{\Q}_2\) to label the split
\'etale lines. The Betti comparison identifies the integral lattice
tensored with \(\Z_2\) with the corresponding intersection lattice
on the \'etale side. All period matrices here map de Rham to Betti.

\subsection{Compatible eigenlines and one integral row}

Write \(s=N+1\) and take the smooth hypersurface and its affine chart
\[
 X:\ \sum_{j=1}^s x_j^N=x_0^N\quad\text{in }\PP^{N+1}_K,
 \qquad Y=X\cap\{x_0\ne0\}
\]
where we put \(x_0=1\) on \(Y\). The group
\(\Delta=\mu_N^s\) scales the last \(s\) coordinates. In middle
cohomology, with pullback action, set
\[
 \theta_a(\xi)=\prod_{j=1}^s\xi_j^a,\qquad
 P_a=N^{-s}\sum_{\xi\in\Delta}\theta_a(\xi)^{-1}\xi^*,
 \qquad V=V_N=\Big(\sum_{a=1}^{N-1}P_a\Big)H^N(X).
\]
Character orthogonality makes the \(P_a\) pairwise orthogonal
idempotents. Coefficient conjugation on the Betti
group algebra sends \(P_a\) to \(P_{[ua]_N}\), so their sum is rational.
The rotations are defined over \(K\). Their pullbacks preserve the
Hodge filtrations, commute with the arithmetic action on geometric
\'etale cohomology and intertwine both comparison maps. Thus the total projector
gives a compatible summand with the intersection Betti lattice.

Each selected line has multiplicity one by
\cite[Proposition~7.4]{Deligne}. Indeed, over an algebraic closure,
rescale \(x_0\) by an \(N\)-th root of \(-1\) to pass to the
all-positive equation. The character tuple
\((-a,a,\ldots,a)\) has no zero coordinate. This change of model is
used only for multiplicity. The diagonal subgroup of \(\Delta\)
acts trivially at infinity and by the nontrivial character
\(\xi\mapsto\xi^a\) on the selected line. The Gysin sequence therefore
identifies each selected part on \(X\) with its restriction to \(Y\).

Let \(R=\rho_1^*\), where \(\rho_j\) multiplies \(x_j\) by \(\zeta_N\).
On \(V\) the compatible algebra
\[
 \Q[R]\simeq\Q[T]/(1+T+\cdots+T^{N-1})
\]
has the \(P_a|_V\) as its split primitive idempotents. In fact the
eigenvalues \(\zeta_N^a\) are distinct. Over \(\Q_2\) its centralizer
in the endomorphism algebra is itself, as one sees after splitting.
Hence the action of \(G_K=\Gal(\A/K)\) on the dyadic realization
is diagonal after scalar extension. In particular it makes sense
to specify its algebraic monodromy group by a character lattice.

\subsection{The periods}
Write \(M\) for the comparison on \(V_N\). For \(x\in Y\) and tangent
columns \(B\) define the regular top form
\[
 \omega_a(x)(B)=(-1)^N\prod_{j=1}^s x_j^{a-1}\det[x\mid B].
\]
It transforms by \(\theta_a\). On \(x_s\ne0\) it equals
\(\bigl(\prod_{j=1}^N x_j^{a-1}\bigr)x_s^{a-N}\,dx_1\wedge\cdots\wedge dx_N\),
by expanding the determinant using
\((x_j^{N-1})_j[x\mid B]=(1,0,\ldots,0)\).
Let \(\eta_a\) be the unique lift of its class on the selected line.

On the simplex \(t_j\ge0,\ \sum_j t_j=1\), oriented by
\(t_1,\ldots,t_N\), take the positive branch \(x_j=t_j^{1/N}\).
Apply \(\prod_j(1-\rho_{j*})\) to this chain. Each face cancels under
the rotation of its zero coordinate. A smooth parametrization is
obtained by setting \(t_j=u_j^N/\sum_i u_i^N\) on a second simplex.
This substitution respects faces and is an orientation-preserving
diffeomorphism on interiors, as seen in the ratios to the last
coordinate. The cycle gives an integral Betti row \(e\) on \(V\).
For \(z=a/N\), the pullback on the positive interior is
\(N^{-N}\prod_j t_j^{z-1}\,dt_1\cdots dt_N\). Successive beta integrals
give \(\prod_{j=1}^N\mathrm B(z,jz)=\Gamma(z)^{N+1}/\Gamma(z+a)\).
All converge since \(z>0\). Comparison and the alternating translates
give
\begin{equation}\label{eq:grid-row}
 e(M\eta_a)=\kappa_a Z_a,\qquad
 \kappa_a=\frac{(1-\zeta_N^a)^{N+1}}{N^N z(z+1)\cdots(z+a-1)}
 \in K^\times .
\end{equation}
Thus the lifts are a basis and the row is nonzero on every line.
For instance, the rational rows \(eR^i\), \(0\le i<N-1\), evaluated
on the columns \(M\eta_a\), give the matrix with entries
\(\zeta_N^{ia}\kappa_a Z_a\). The Vandermonde determinant is nonzero,
so these rows form a basis of the Betti dual. In these coordinates
the operator on cohomology acts on the left of \(M\), and its action
by precomposition on the row space is the dual map.

\subsection{The locus in split coordinates}

Let \(b_a\) be the vector of the Betti eigenline normalized by
\(e(b_a)=1\), and replace \(\eta_a\) by
\(\eta'_a=\kappa_a^{-1}\eta_a\). The normalization uses only
algebraic scalars. Then \(M\eta'_a=Z_ab_a\), whence in arbitrary
algebraic bases
\[
                  M=B_0\operatorname{diag}(Z_a)D_0,\qquad
                  B_0,D_0\in\GL_{N-1}(\A).
\]
Recovering the diagonal entries and using inversion proves the
field identities of Theorem~\ref{thm:matrix}. In particular
\(\trdeg_{\A}\A(M)=r_N\), since the \(\gamma_a\) are algebraic
over \(\A(Z_a:a\in S)\) and reflection recovers \(\pi\).

Let \(T_N\subset\Gm^S\) denote the split torus given by the
character quotient
\[
          \Z^S\longrightarrow\mathcal X_N:=\operatorname{im} H_N,
          \qquad e_a\longmapsto h_a.
\]
Here \(\mathcal X_N\) is the integral image in \(\Z^{U_N}\).
Thus \(T_N\) is given by \(t^m=1\) for \(m\in\ker_{\Z}H_N\).
By \eqref{eq:pullback}, the kernel of the label map on the
\(Z_a\) is exactly \(\ker_{\Z} H_N\).
Proposition~\ref{prop:orbit} now identifies the \(\A\)-locus of
\(M\) in \(\GL_{N-1}\) with
\begin{equation}\label{eq:locus}
          \{B_0\operatorname{diag}(Z_a t_a)D_0:t\in T_N(\C)\}.
\end{equation}
The ambient open set matters. The closure in the space of all
matrices also contains zero, since \(\sum_a m_a=0\) for
\(m\in\ker_{\Z}H_N\) by adding its equations at \(1\) and
\(-1\). Hence scalar matrices belong to the diagonal torus.

\subsection{One split prime}

Choose a prime \(p\equiv1\bmod N\) by Dirichlet's theorem and a place
\(\mathfrak p\mid p\) of \(K\). Write \(A\) for a geometric
Frobenius lift at \(\mathfrak p\). Put \(c=(p-1)/N\) and let
\(\chi:\F_p^\times\to\mu_N(K)\) be determined by
\(\chi(t)\equiv t^c\bmod\mathfrak p\). Reduction is bijective on
these roots of unity. For \(\zeta_p=\exp(2\pi i/p)\) define
\(G_a=\sum_{t\in\F_p^\times}\chi(t)^a\zeta_p^t\).

\begin{prop}\label{prop:grid-frob}
The eigenvalue of \(A\) on the \(a\)-line is the dyadic image of
\(\lambda_a=(-1)^N G_a^N\in K^\times\). With
\(v_{\mathfrak p}(p)=1\) and \(\sigma_u(\zeta_N)=\zeta_N^u\),
\[
 v_{\mathfrak p}(\sigma_u\lambda_a)=h_a(u).
\]
\end{prop}

\begin{proof}
The same equation defines a smooth proper model at \(\mathfrak p\)
since \(p\nmid N\). Proper smooth base change and the trace formula
\cite[Theorems~20.4 and 25.1]{Etale} identify the alternating trace
of \(\xi^*A\) with the number of fixed points of the \(p\)-power map
followed by \(\xi\). Each point has multiplicity one since the
differential vanishes. Outside middle degree the hyperplane classes
account for all cohomology by weak Lefschetz and duality, and have
trivial character. On the counting side a zero affine coordinate
makes the count on its stratum independent of that rotation.
At infinity simultaneous rotation leaves the count unchanged.
Neither kind of stratum contributes to \(\theta_a\).

At an affine fixed point with all coordinates nonzero,
\(t_j=x_j^N\in\F_p^\times\), \(\sum_jt_j=1\), and
\(\xi_j\chi(t_j)=1\). Conversely these conditions allow all \(N\)
lifts in each coordinate. Hence the number of lifts of a given
tuple is \(\prod_j\sum_{b=0}^{N-1}(\xi_j\chi(t_j))^b\).
Extracting the coefficient of \(\theta_a\) gives
\[
 (-1)^N\lambda_a
 =J_a=\sum_{\substack{t_j\in\F_p^\times\\ \sum_jt_j=1}}
                 \prod_j\chi(t_j)^a\in K .
\]
In \(G_a^s\) the tuples of sum zero cancel by simultaneous scaling
since \(\chi^{sa}=\chi^a\ne1\). Scaling the other tuples to sum one
gives \(G_a^s=J_aG_a\). Also
\[
 |G_a|^2=\sum_{w\in\F_p^\times}\chi(w)^a
                    (p\one_{\{w=1\}}-1)=p
\]
by grouping the two summation variables by their ratio. This gives
the asserted eigenvalue.

Extend the valuation to \(K(\zeta_p)\). Since \(p\) splits completely,
\(\varpi=\zeta_p-1\) has valuation \(1/(p-1)\) by the Eisenstein
criterion, and the valuation on \(K^\times\) is integral. For
\(1\le b<N\) expand
\[
 G_b=\sum_{j=0}^{p-1} C_j\varpi^j,\qquad
 C_j=\sum_{t=1}^{p-1}\chi(t)^b\binom tj .
\]
Modulo \(\mathfrak p\) the summand is \(t^{cb}\binom tj\).
For \(j<j_0=p-1-cb\) all degrees lie strictly between zero and
\(p-1\), so \(C_j\equiv0\). At \(j=j_0\) the leading term gives
\(C_{j_0}\equiv-1/j_0!\). The term of index \(j_0\) has valuation
\(1-b/N<1\), strictly smaller than all other terms. Extending
\(\sigma_u\) to fix \(\zeta_p\) is possible since \((p,N)=1\).
It carries \(G_a\) to \(G_{[ua]_N}\), which proves the formula.
\end{proof}

\subsection{The arithmetic torus}

We give both inclusions on the character lattice. The argument
in \cite[Theorem~4.5]{WangThree} uses the order of \(\mu(K)\)
as a uniform exponent. Retaining the \(N\)-th roots arising in
the Gauss sums gives a smaller exponent.

\begin{prop}\label{prop:component}
Write \(\rho=(\rho_a)_{a\in S}\) for the split representation
of \(G_K\) and \(G_N\) for its Zariski closure over
\(\overline{\Q}_2\). Put \(\epsilon_N=1\) for even \(N\) and
\(\epsilon_N=2\) for odd \(N\). Then
\[
       G_N^\circ=T_N,\qquad g^{\epsilon_N}\in T_N
             \quad(g\in G_N).
\]
For any one prime as in Proposition~\ref{prop:grid-frob},
the identity component of the Zariski closure of the group
generated by any positive power of \(A\) is already \(T_N\).
\end{prop}
\begin{proof}
Let \(m\in\ker_\Z H_N\). We have \(\sum_a m_a=0\), and evaluation
at \(1\) now gives \(\sum_a a m_a=0\).
For a split prime as above put \(B=\prod_a G_a^{m_a}\).
The automorphism fixing \(K\) and sending \(\zeta_p\) to
\(\zeta_p^c\) multiplies \(G_a\) by \(\chi(c)^{-a}\), so
\(B\in K^\times\). We have \(\lambda^m=B^N\) by the sign
cancellation. This is a unit at all places over \(p\) by the
valuation formula. Outside \(p\), each \(\lambda_a\) is a unit
because it is an algebraic integer and
\(\lambda_a\overline{\lambda_a}=p^N\). At each complex embedding
all \(\lambda_a\) have modulus \(p^{N/2}\), so \(B\) has modulus
one. Thus \(B\) is a unit all of whose conjugates have modulus one.
By Kronecker's theorem it is a root of unity. The roots of unity
in \(K\) have order dividing \(\operatorname{lcm}(2,N)\).
Indeed a primitive root of order \(d\) in \(K\) would give
\(\varphi(\operatorname{lcm}(d,N))=\varphi(N)\), allowing at
most one extra factor of two for odd \(N\).
Consequently \((\lambda^m)^{\epsilon_N}=1\).

All but finitely many degree-one primes of \(K\) lie over such
split primes. The primes of higher residue degree have Dirichlet
density zero, since their inverse norm sum is bounded by
\([K:\Q]\sum_p p^{-2}\). By Chebotarev, degree-one Frobenius
classes meet every conjugacy class in every finite Galois quotient.
The continuous character \((\rho^m)^{\epsilon_N}\) is therefore
identically one. These polynomial identities on the diagonal
torus pass to \(G_N\), giving \(G_N^\circ\subseteq T_N\).

Conversely, if a character \(m\in\Z^S\) is trivial on the
identity component of the closure of \(\langle A^d\rangle\),
\(d\ge1\), then \((\lambda^m)^d\) has finite order because
the component group is finite. All conjugate valuations vanish.
Proposition~\ref{prop:grid-frob} implies \(H_Nm=0\).
This proves the other inclusion already for that cyclic group.
\end{proof}

The character presentation agrees in the two split realizations
because both use the projectors \(P_a\) with the fixed embeddings.
Together with \eqref{eq:locus} this proves
Theorem~\ref{thm:matrix}. The uniform bound for the component
group used a density-one set of primes. A single split prime
suffices to detect unequal weights.

\section{Uniform tensor tests and dyadic markings}\label{sec:frob}

This section preserves the rational tensor construction of
\cite{Wang}. It now has two direct tests, one for cyclicity
of a row under Frobenius and one for injectivity of the period
functional on algebraic vectors. We also sharpen the exponent
in the marking bound by using the full character kernel.

\subsection{One shift for every support of bounded degree}

Let a finite group \(\mathcal D\) act faithfully on a free
abelian group \(\mathcal X\), permuting a nonempty generating
list \((w_s)_{s\in S}\) through an action on its indices.
For a word \(\alpha\) in \(S\), let \(w(\alpha)\) be the sum
of the weights of its letters, counting repetitions. The empty
word has weight zero.

\begin{lem}\label{lem:shift}
There is a fixed nonempty word \(\delta\) such that \(w(\delta)\)
has trivial stabilizer in \(\mathcal D\). For every integer \(D\ge0\)
there is an integer \(1\le L\ll D+1\) for which the map
\begin{equation}\label{eq:shift-inj}
 (\sigma,H)\longmapsto \sigma\bigl(Lw(\delta)+H\bigr)
 \quad\text{on }\mathcal D\times\mathcal H_D,\qquad
 \mathcal H_D=\{w(\alpha):|\alpha|\le D\},
\end{equation}
is injective. The implied constant depends only on the action and
the list of weights.
\end{lem}

\begin{proof}
Order the labels \(s_1,\ldots,s_b\). For each nonidentity
\(\sigma\in\mathcal D\) the vector polynomial
\[
             \sum_{j=1}^b T^{j-1}(\sigma-1)w_{s_j}
           \quad\text{in }(\mathcal X\otimes\Q)[T]
\]
is nonzero. Otherwise \(\sigma\) would fix every generator of
\(\mathcal X\), contrary to faithfulness. Any one nonzero coordinate
has finitely many roots. Choose a positive integer \(T_0\) avoiding
all the exceptional sets, and take \(\delta\) to contain exactly
\(T_0^{j-1}\) copies of \(s_j\) in the chosen order. This proves the
first assertion. For trivial \(\mathcal D\) we can take \(T_0=L=1\).

Otherwise fix a norm on \(\mathcal X\otimes\mathbb R\) and put
\[
 B=\max_{s\in S}\|w_s\|,\qquad
 \epsilon=\min_{\sigma\ne\tau}
       \|\sigma w(\delta)-\tau w(\delta)\|>0 .
\]
The weights are permuted by the group, so
\(\|\sigma H\|\le BD\) for every \(H\in\mathcal H_D\).
Take \(L=\lfloor 2BD/\epsilon\rfloor+1\). Equality of two outputs
of \eqref{eq:shift-inj} would give
\[
      L\|\sigma w(\delta)-\tau w(\delta)\|
          =\|\tau H'-\sigma H\|\le 2BD .
\]
Thus \(\sigma=\tau\), whence \(H=H'\).
\end{proof}

For the rest of the section specialize to \(\mathcal X_N\),
with \(w_a=h_a\) and \(\mathcal D=U_N\) acting by
\((uH)(v)=H(uv)\). The orbit of \(h_1\) is free, as seen at
\(v=1\). We can take \(\delta=(1)\) and keep the dependence
on \(N\) out of the tensor degree.

\begin{prop}\label{prop:uniform}
In \eqref{eq:shift-inj} take the one-letter word \(\delta=(1)\).
For \(D\ge1\) either of
\[
                         L=D(N-1)+1,\qquad L=6D
\]
works for all words of length at most \(D\). For \(D=0\) one
may take \(L=1\). A positive shift of this form that works for
the whole set \(\mathcal H_D\) necessarily satisfies \(L>D\).
\end{prop}

\begin{proof}
The first bound follows by evaluating at \(v=1\). The \(N-[u]_N\)
are distinct integers and \(0\le H(u)\le D(N-1)\).
For the second, we claim
\begin{equation}\label{eq:uniform-gap}
          \max_{v\in U_N}|[uv]_N-[u'v]_N|\ge N/6
                       \qquad(u\ne u').
\end{equation}
Let \(g=\gcd(u-u',N)\) using integer representatives and put
\(M=N/g\ge2\). The possible residues \((u-u')v\bmod N\) are
exactly \(g t\bmod N\) for \(t\in U_M\). Indeed
\((u-u')/g\) is a unit modulo \(M\), and any unit modulo \(M\)
can be lifted to one modulo \(N\) by prescribing residue \(1\)
at the primes dividing \(N\) but not \(M\).

There is always a unit \(t\) in \([M/6,M/2]\). Take \(1\) for
\(M=2\) and \((M-1)/2\) for odd \(M\). If \(4\mid M\) use
\(M/2-1\). In the remaining case \(M=2l\) with \(l\ge3\)
odd, take \(l-2\), which is odd and prime to \(l\). These choices
satisfy the two inequalities, including \(M=6\).
For the resulting \(v\), the ordinary integer difference of the
two residues is congruent to \(gt\) modulo \(N\). Its absolute
value is at least \(gt\), proving \eqref{eq:uniform-gap}.

If \(u(Lh_1+H)=u'(Lh_1+H')\) and \(u\ne u'\), evaluation at
this \(v\) implies
\[
                 LN/6\le |H'(u'v)-H(uv)|\le D(N-1).
\]
This is impossible at \(L=6D\) for \(D>0\). For \(u=u'\) the
equality gives \(H=H'\). Finally if \(1\le L\le D\), then
\(H=Lh_{N-1}\) belongs to \(\mathcal H_D\) and
\(Lh_1+H=LN\one\) is fixed by \(1\) and \(-1\), which are distinct
in \(U_N\). This proves the necessity assertion.
\end{proof}

\subsection{The rational summand and its row}

Let \(\alpha_1,\ldots,\alpha_k\) be words of lengths at most \(D\)
with distinct weights \(H_j\). Prefix \(L\) copies of the letter
\(1\) to form \(\beta_j\), using the smaller bound in
Proposition~\ref{prop:uniform} for \(D\ge1\) and \(L=1\) for
\(D=0\). A word \(\beta\) of length \(d\) gives
\(P_\beta=\bigotimes_{i=1}^d P_{\beta_i}\) on \(V_N^{\otimes d}\).
Use a separate copy for each \(j\), and in it put
\[
       Q_j=\sum_{u\in U_N}P_{u\beta_j},\qquad
       W=\bigoplus_{j=1}^k Q_j V_N^{\otimes|\beta_j|}.
\]
The action on a word multiplies each letter by \(u\) modulo \(N\).
The first letter distinguishes the conjugates in each copy.
Their idempotents are orthogonal and coefficient conjugation
permutes them, so the sum belongs to the rational endomorphism
algebra generated by the rotations on the factors. It therefore
defines compatible summands over \(K\). The dimension is
\(k\varphi(N)\), and for \(D\ge1\) the tensor degree is at most
\(\min(ND+1,7D)\). Equip \(W\) with the intersection lattice
in the direct sum of tensor lattices.

\begin{prop}\label{prop:cyclic}
Let \(e_W\) be the restriction of the row with component
\(e^{\otimes|\beta_j|}\) on each copy. This integral row is
cyclic on the dyadic realization under every positive power
of a single split Frobenius \(A\). Moreover, for the corresponding
complex comparison \(M_W\) and any algebraic Betti functional
\(f\) nonzero on every split line, the map
\[
         W_{\dR}(\A)\longrightarrow\C,\qquad
                       v\longmapsto f(M_Wv)
\]
is injective.
\end{prop}
\begin{proof}
For a word write \(b_\beta,\eta'_\beta\) for the respective
tensors of the normalized bases and \(Z_\beta,\lambda_\beta\)
for the corresponding products. On the split lines indexed
by \((j,u)\) one has
\[
 e_W(b_{u\beta_j})=1,\qquad
 M_W\eta'_{u\beta_j}=Z_{u\beta_j}b_{u\beta_j},\qquad
 w(u\beta_j)=u(Lh_1+H_j).
\]
These identities tensor the individual identities for each
letter. Coefficient conjugation of a projector does not act on
the complex numbers in the comparison matrix.

The displayed weights are pairwise distinct by
Proposition~\ref{prop:uniform}. By
Proposition~\ref{prop:grid-frob}, the ratio of any two different
indexed eigenvalues has nonzero valuation at some conjugate
place. No positive power of the ratio is one. For \(d\ge1\)
the rows \(e_W A^{di}\), \(0\le i<k\varphi(N)\), give a
Vandermonde matrix with nodes \(\lambda_{u\beta_j}^d\)
after comparison and extension of scalars. Its invertibility
proves cyclicity.

Now write \(v=\sum d_{ju}\eta'_{u\beta_j}\) with coefficients in
\(\A\). A vanishing value of the functional means
\[
             \sum_{j,u}d_{ju} f(b_{u\beta_j}) Z_{u\beta_j}=0 .
\]
The weights of these monomials in the \(Z_a\) are distinct.
Proposition~\ref{prop:sep} forces every coefficient to vanish.
Since \(f(b_{u\beta_j})\ne0\), this gives \(v=0\).
\end{proof}

Cyclicity and injectivity thus follow from different facts.
Only the second part uses the CM cancellation result. In
particular a Vandermonde determinant alone supplies no
transcendence estimate.

\subsection{Marking the original lattice}

For a finite extension \(E/K\) and a representation \(V\) with
stable lattice \(\Lambda\) over \(\Z_2\), write \(E(V,m)\) for
the fixed field of the kernel of the \(G_E\)-action on
\(\Lambda/2^m\Lambda\), for \(m\ge1\).
Here and below \(V=V_{N,2}\) has dimension \(b=N-1\) and
\(\Lambda\) is the intersection lattice from
Section~\ref{sec:fermat}.

\begin{thm}\label{thm:mark}
Every \(W\) above, and more generally every stable rational
summand of a finite direct sum of tensor powers with the
intersection lattice, satisfies
\[
    E(W,m)\subseteq E(V,m),\qquad [E(V,m):E]\le 2^{mb}.
\]
For \(m\ge2\) we have the stronger bound
\begin{equation}\label{eq:dyadic}
        [E(V,m):E]\le 2^{\,2b+(m-2)r_N},
          \qquad r_N=1+\varphi(N)/2 .
\end{equation}
One field works simultaneously for all the indicated summands.
\end{thm}

\begin{proof}
An operator congruent to the identity modulo \(2^m\) on
\(\Lambda\) induces the identity modulo \(2^m\) on every tensor
power by multilinearity. If \(\Lambda'\) is the ambient direct
sum lattice and \(L=W\cap\Lambda'\), then
\(W\cap 2^m\Lambda'=2^mL\) by division by \(2^m\) in the
rational subspace. This proves the field inclusion without
requiring integral projectors.

Put \(C_2=\Q_2[R]\) in the dyadic realization and
\(\mathcal O=C_2\cap\operatorname{End}_{\Z_2}(\Lambda)\).
This is a free order of rank \(b\) by clearing denominators
in a basis. The image \(\mathcal G=\rho(G_E)\) lies in
\(\mathcal O^\times\) by the centralizer calculation of
Section~\ref{sec:fermat}. Again division gives
\[
 \mathcal O\cap 2^m\operatorname{End}_{\Z_2}(\Lambda)
                            =2^m\mathcal O.
\]
Counting the elements of \(\mathcal O/2^m\mathcal O\) proves
the first bound.

The subgroup \(H=\mathcal G\cap(1+4\mathcal O)\) has index at
most \(2^{2b}\). Since \(\mathcal O\) is commutative, logarithm
and exponential give inverse group isomorphisms
\[
           1+2^j\mathcal O\ \longleftrightarrow\ 2^j\mathcal O
                     \qquad(j\ge2).
\]
Indeed terms of degree \(n\) in both series belong to
\(2^{nj-(n-1)}\mathcal O\), by the bounds on \(v_2(n)\)
and \(v_2(n!)\). This also justifies composition of the series.
In a finite splitting field all coordinates of elements of
\(\mathcal O\) are integral by their characteristic polynomials
on \(\Lambda\). We may thus apply the logarithm coordinatewise.
By Proposition~\ref{prop:component}, for \(g\in H\) and
\(q\in\ker_{\Z}H_N\) we have
\[
        \epsilon_N\sum_a q_a(\log g)_a=0.
\]
The common kernel in split coordinates has dimension \(r_N\).
Consequently \(D_H=\langle\log H\rangle_{\Q_2}\subset C_2\)
has dimension at most \(r_N\), since the splitting is an
isomorphism after scalar extension. Put \(L_H=D_H\cap\mathcal O\).
Then \(\log H\subseteq4L_H\) and
\(D_H\cap2^m\mathcal O=2^mL_H\). At most
\(|4L_H/2^mL_H|\le2^{(m-2)r_N}\) residue classes occur in \(H\).
Multiplying by the index bound proves \eqref{eq:dyadic}.
\end{proof}

The pairing bound in \cite{Wang} has slope
\(1+\lfloor(N-1)/2\rfloor\) in \(m\). Formula~\eqref{eq:dyadic}
uses all the weight relations. The slope is an upper bound,
with no assertion about the dimension of the \(2\)-adic
analytic image.

\section{Lean statements and verification}\label{sec:proofs}

\subsection{The two closed results}

The accompanying source archive uses Lean 4.34.1. The entry
point \code{LangRohrlich.ClosedAudit.all_denominators} in
\code{AuditClosed.lean} expands the base and the field generators.
In mathematical notation its statement is
\[
 \begin{gathered}
  \forall n\in\mathbb N,\quad 2<n\ \Longrightarrow\\[-2pt]
  \trdeg_{\A}\A\bigl(\{\pi\}\cup
       \{\Gamma(a/n):a\in\mathbb N,\ 1\le a<n\}\bigr)
         =\left(1+\lfloor\varphi(n)/2\rfloor\right)_{\rm card}.
 \end{gathered}
\]
The right-hand side is cast from the natural numbers to cardinals.
The division is exact for \(n>2\). The generators other than \(\pi\) are indexed by
the subtype of \code{Finset.Ico 1 n}. The theorem
takes just \(n\) and the inequality. In particular, its type has
no parameter for a period bound, a comparison principle or a
CM label theorem.

In the namespace \code{LangRohrlich.DirectEP} the theorem
\code{full_denominator} is the proof used for this expanded
statement. The theorem \code{full_ideal} identifies the kernel of
evaluation at \code{tuple n} with \code{Relations.equalIdeal}.
It assumes a nonzero natural modulus, automatic here. The index
type is \code{Option (Grid n)}, with the extra index assigned
to \(\pi\). The weight \code{formalWt} of a monomial of exponent
\(m\) is \(B_Nm/N\). A generator of \code{equalIdeal} is
\(X^m-cX^n\) with equal weights and \(y^m=cy^n\), \(c\in\A\).
All entries are nonzero, so the coefficient is precisely the
one in \eqref{eq:ideal}. The proof establishes the existence
of the algebraic ratio and separation on distinct weight classes.

\subsection{From the upstream statements to the grid}

The file \code{ImportEP.lean} uses two declarations of
\cite{OAI} in the exponential namespace.
\begin{center}
\small
\src{Proofs/ExponentialPi.lean\#L141-L145}{\code{EP.Labels.assembled}}\qquad
\src{Proofs/ExponentialIndependence.lean\#L176-L180}{\code{EP.GammaLabels.assembled}}
\end{center}
See the specifications of
\src{Exponential/Fields/EPSpec.lean\#L97-L104}{\code{Labels}} and
\src{Exponential/Fields/EPSpec.lean\#L163-L181}{\code{GammaLabels}}.
One choice of \(L\) is made for the entire proof. For \(\pi\)
the formalization uses
\src{Exponential/Fields/EPConj.lean\#L312-L318}{the Tate class}
directly. The formal rank calculation passes to the \(N\)-th
powers \(Z_a\), then uses equality of transcendence degrees
under the algebraic extension back to the grid. The table lists the local proof files.

\begin{center}
\small\renewcommand{\arraystretch}{1.15}
\begin{tabular}{@{}lp{.55\textwidth}@{}}
\hline
\strut Source & Mathematical role\\
\hline
\strut\code{LRBridge.lean} & Fields, powers and the period row\\
\code{LROdd.lean}, \code{LROddSine.lean} & Odd characters and the sine identity\\
\code{LRIdeal.lean} & Evaluation and binomial generators\\
\code{LRLabels.lean} & Rank and cancellation for the grid\\
\code{FermatEP.lean} & Cyclotomic descent and finite tests\\
\code{ImportEP.lean} & Instantiation with the two CM proofs\\
\code{AuditClosed.lean} & Expanded statement and axiom checks\\
\hline
\end{tabular}
\end{center}

\subsection{Replaying the proofs}

The archive records the Lean compiler revision
\code{5045d0056413}, Mathlib \code{d13f23b723b8} and OpenAI
\code{0a7d702ba75d}. The selected OpenAI source files are
taken from the source archive distributed with Xiang's project
\cite{Xiang}. We give the verification procedure to distinguish
reuse of proof terms from the introduction of hypotheses.

\begin{enumerate}
\item We use the solution export for
\code{AlgebraicIndependenceEPi} hosted by Sutherland
\cite{MIT}. The export is a source of intermediate proofs common
to two developments. The Gamma result does not follow merely
from algebraic independence of \(e\) and \(\pi\).
The file \code{boundary.txt} names seven roots, six in
\code{Curves} and one in \code{Exponential}. Their dependencies
include 54 assembly declarations counting the roots themselves.
The parser is from \cite{Export}. With Lean alone imported, the
driver sent 122,911 new constants to the Lean kernel for replay.
\item In a second environment with the common imports, the
driver checked 5,029 overlapping OpenAI declarations and
replayed 16,885 new constants. The overlap checks and the
selection of dependencies are in \code{MITDriver.lean}.
The archive includes 611 OpenAI source modules in total.
The file \code{EPAssembled.lean} assembles another 46 proof
declarations from the pinned source, with the dependencies
recorded in \code{assembly-trace.json}.
\item A fresh process imported the completed proof and checked
the expanded statement. Traversing the type and proof dependencies
from \code{all_denominators} reached 167,027 constants. A
separate traversal from \code{full_ideal} reached 165,123.
Each traversal found 100 OpenAI assembly declarations.
For both CM results, both numerical entry points and
\code{full_ideal}, the output of \texttt{\#print axioms} consists of
\[
      \code{propext},\qquad\code{Classical.choice},\qquad
      \code{Quot.sound}.
\]
These are the standard Lean axioms of propositional extensionality,
choice and quotient soundness. In particular neither an extra
axiom for an upstream theorem nor \code{sorryAx} occurs.
\end{enumerate}

\paragraph{Reproduction and scope.}
The ancillary file \code{LR-EP-lean434.zip} contains the sources,
manifests, build scripts and logs. Extract it in an empty directory
and follow \code{README.md}. The source route runs
\code{bash rebuild.sh} on x86-64 Linux and downloads the pinned
toolchain, Mathlib artifacts and proof export. Resource requirements
are in the accompanying \code{README.txt}. The files
\code{logs/AuditClosed.log} and \code{logs/proof-reach.log}
record the build checks. The ancillary file \code{FinalAudit.txt}
gives the commands and output of the two separate traversals
following a fresh import. Supplementary \code{leanchecker} runs
check selected modules against their imports. We do not claim
a fresh verification of all of Mathlib or external certification
of these new statements by the host of the export.

The verified numerical and ideal statements are \eqref{eq:main}
and \eqref{eq:ideal}. The formal theorems \code{fermat_row} and
\code{fermat_matrix} take explicit data, respectively separated
weights with nonzero row factors, and an invertible matrix with
algebraic lines and the specified period row. The geometric
construction of those data, the lattice-basis reformulation
\eqref{eq:sat}, the algorithm for the positive coefficients,
and the arithmetic monodromy and marking arguments are given
in the text. They are outside the scope of the two closed
numerical and ideal checks.

\subsection*{Acknowledgment}
OpenAI's ChatGPT assisted with the mathematical development,
the Lean formalization and proof replay, and preparation of the
manuscript. The CM label theorems and their upstream proofs are
due to OpenAI. The verification files made available by
A.~V. Sutherland and the source distribution by L.~Xiang
facilitated the proof replay.

\end{document}